\documentclass{amsart}
\usepackage[margin=1in]{geometry}
\usepackage{amssymb,bbm}
\usepackage[dvipsnames,svgnames,table]{xcolor}
\usepackage[linktocpage=true,colorlinks=true,linkcolor=magenta!75!gray,citecolor=TealBlue!75!gray]{hyperref}

\newtheorem{theorem}{Theorem}[section]
\newtheorem{lemma}[theorem]{Lemma}
\newtheorem{corollary}[theorem]{Corollary}
\numberwithin{equation}{section}

\newcommand{\R}{\mathbb{R}}
\newcommand{\dd}{\,\mathrm{d}}
\newcommand{\sgn}{\operatorname{sgn}}

\title[Hard-sphere Boltzmann equation in space dimension one]{Unconditional pointwise bounds for the hard-sphere Boltzmann equation in space dimension one}
\author{Yuzhe Zhu}
\address{SSE, The Chinese University of Hong Kong, Shenzhen}
\email{zhuyuzhe@cuhk.edu.cn}
\date{December 1, 2026}
\begin{document}

\begin{abstract}
We establish unconditional pointwise bounds for the hard-sphere Boltzmann equation in space dimension one. For initial data with polynomial velocity decay and finite relative entropy with respect to a fixed Maxwellian, we prove that this velocity decay is propagated for all time without any smallness assumption. The proof combines a pointwise comparison of the gain and loss terms with one-dimensional interaction estimates. Combined with local well-posedness, these bounds yield global well-posedness.
\end{abstract}

\maketitle

\section{Introduction}
A basic question for the space inhomogeneous Boltzmann equation is whether pointwise bounds on the initial data are propagated globally in time. While global weak existence is known in the class of renormalized solutions \cite{DL}, the theory does not control macroscopic quantities or pointwise properties. On the other hand, sufficiently strong pointwise velocity decay controls the macroscopic densities and allows for unique continuation of local solutions within the framework of the local well-posedness theory. 

We consider the hard-sphere Boltzmann equation in space dimension one, and prove that pointwise bounds can be propagated on every finite time interval, without any smallness assumption on the initial data. The estimate depends only on the initial weighted supremum norm and the relative entropy with respect to a fixed Maxwellian. 

Let $T>0$, and $\Omega$ be either the real line $\R$ or a periodic interval $\R/\ell\mathbb{Z}$ of length $\ell\ge1$. For $(t,x,v)\in[0,T]\times\Omega\times\R^3$, we consider the solution $f=f(t,x,v)\ge0$ of
\begin{align}\label{Bol}
\begin{cases}
\partial_t f+v_1\partial_x f=Q(f,f)& {\quad\rm in\quad}[0,T]\times\Omega\times\R^3,\\
f(0,x,v)=f_0(x,v)& {\quad\rm in\quad}\;\!\Omega\times\R^3.
\end{cases}
\end{align}
For pre-collision velocities $v,w\in\R^3$ and a unit vector $\sigma\in\mathbb{S}^2$, the post-collision velocities are
\begin{align*}
v'=\frac{v+w+|v-w|\;\!\sigma}{2}, \qquad w'=\frac{v+w-|v-w|\;\!\sigma}{2}.
\end{align*}
Let $\dd\sigma$ denote the surface measure on $\mathbb{S}^2$ with $\int_{\mathbb{S}^2}\!\!\dd\sigma=1$. The hard-sphere collision operator is 
\begin{align*}
Q(f,f)(t,x,v)=\int_{\R^3\times\mathbb{S}^2}\!|v-w|\,[f'f_*'-ff_*]\dd w\dd\sigma. 
\end{align*}
Here we used the shorthand $f_*=f(t,x,w)$, $f'=f(t,x,v')$, and $f_*'=f(t,x,w')$. The collision operator can be decomposed into the gain and loss
terms as $Q=Q^+-Q^-$ with
\begin{align*}
Q^+=\int_{\R^3\times\mathbb{S}^2}\!|v-w|\,f'f_*'\dd w\dd\sigma,\qquad
Q^-=f\!\int_{\R^3}\!|v-w|\,f_*\dd w.
\end{align*}
Let us fix a Maxwellian 
\begin{align*}
\mu(v)=a_0\;\!e^{-c_0|v|^2},\qquad a_0,c_0>0. 
\end{align*}
For $f\ge0$, its relative entropy with respect to $\mu$ is defined by 
\begin{align}\label{eq:entropy}
\mathcal{H}(f\;\!|\;\!\mu)=\int_{\Omega\times\R^3}\!\left(f\log\frac{f}{\mu}-f+\mu\right)\!\dd x\dd v.
\end{align}

Our main result is the following a priori estimate. 
\begin{theorem}\label{www}
Let $p>6$, and $f:[0,T]\times\Omega\times\R^3\to\R_+$ be a solution of \eqref{Bol} such that 
\begin{align*}
M_0:= \|\langle v\rangle^p f_0\|_{L^\infty_{x,v}}<\infty,\qquad
\mathcal{H}_0:=\mathcal{H}(f_0\;\!|\;\!\mu)<\infty.
\end{align*}
Then there is some $C_0>0$ depending only on $a_0,c_0,\mathcal{H}_0,p$ such that, for any $t\in[0,T]$, 
\begin{align}\label{bound}
\|\langle v\rangle^pf(t)\|_{L^\infty_{x,v}} &\le M_0\;\!e^{C_0(1+t)}. 
\end{align}
Here and throughout, $\langle v\rangle:=(1+|v|^2)^{1/2}$. 
\end{theorem}

The pointwise estimate, together with the local well-posedness result (see for instance \cite{DHWY,Cao}), implies the following consequence. 

\begin{corollary}\label{gwp}
Under the same assumptions on the initial data as in Theorem~\ref{www}, there exists a unique solution of \eqref{Bol} on $[0,\infty)\times\Omega\times\R^3$ satisfying \eqref{bound} on $[0,\infty)$. 
\end{corollary}

A basic open problem for the space inhomogeneous Boltzmann equation is the possible finite-time blowup of solutions with large Schwartz initial data. For the space homogeneous equation, global regularity across the physical range of interactions has been established in \cite{MV,He,GS,ISV}. For space inhomogeneous case, the compressible Euler equation arises as a hydrodynamic limit of the Boltzmann equation \cite{Caflisch,BGL}, motivating the question of whether singularities in Euler flows have counterparts at the kinetic level. For smooth, rapidly decaying initial data, it was shown in \cite{IS22} that solutions to a broad class of non-cutoff Boltzmann equations remain smooth as long as the hydrodynamic quantities are bounded pointwise. In particular, ordinary Euler shocks do not create kinetic singularities. Euler implosions are more delicate to rule out, as the fluid amplitudes themselves diverge and conditional regularity no longer applies; see \cite{MRRS,SWZ,BCGJVY,JSWZZ} for more details. Despite this, it was shown in \cite{GHS} that none of the known smooth Euler implosions can be lifted to kinetic singularities. 

The situation in space dimension one is more favorable at both the fluid and kinetic levels. On the fluid side, one-dimensional Euler flows do not have the space focusing behind higher-dimensional implosions; see \cite{CYZ}. On the kinetic side, transport occurs only to the left or right, according to the sign of $v_1$. This observation underlies the one-dimensional interaction functional estimates that can be traced back to \cite{Tartar,Bony}. The method was later used in \cite{Cer} to estimate the gain and loss terms in collision integrals. 

In \cite{BCP,Wynter}, the interaction method was combined with an angular averaging technique to establish global a priori estimates. Their argument controls the gain term without using the loss term, and the large-data results require a bounded collision kernel that decays at large relative speeds and vanishes near zero relative speed. This excludes the hard-sphere kernel $|v-w|$. 

In Section~\ref{integral}, we also exploit an interaction functional to estimate the collision integral. The one-dimensional functional directly controls the integral with the one-component weight $|v_1-w_1|$, the relative speed in the space direction. The full hard-sphere kernel $|v-w|$ can be recovered with the help of the entropy dissipation. In Section~\ref{cha}, we take
advantage of the loss term in the weighted supremum estimate to absorb a leading part of the gain term. The remainder is bounded by a flux weighted by $|v_1-w_1|$, which we can control along characteristics. Furthermore, applying the same gain and loss comparison to the differentiated equations, one is able to obtain the propagation of regularity by induction on the order of derivatives.

We remark that when $\Omega=\R$, the solution $f$ may have infinite total mass and energy. To handle this and obtain estimates uniform in the period $\ell\ge1$, we introduce an auxiliary Maxwellian $g$ in Section~\ref{pre} and work with $(f-g)_+$ whenever global integrability is needed, since its mass and energy are bounded by the initial relative entropy. On the unit periodic interval, one can simply work directly with $(f-g)_+$ replaced by $f$. \\[4pt]
\textbf{Use of AI.}
We used AI with the aim of understanding the regularity and singularities of the Boltzmann equation through a simpler BGK toy model sharing the same scaling. An older generation of AI assisted the human with the proof for the BGK models, and a newer edition of the human assisted AI with the extension to the hard-sphere Boltzmann equation. Rather uneventfully, the latest generation of AI appears able to work out the proof on its own, without going through this workflow. For the time being, we refined and rewrote the proofs for the new humans. 

\section{Preliminaries}\label{pre}
Consider the solution $f$ of \eqref{Bol} in $[0,T]\times\Omega\times\R^3$ with $\mathcal{H}(f_0\;\!|\;\!\mu)\le \mathcal{H}_0$ for $\mu(v)=a_0\;\!e^{-c_0|v|^2}$. Unless stated otherwise, the letter $C$ denotes a positive constant depending only on $a_0,c_0,\mathcal{H}_0$. 

We recall the classical \emph{H}-theorem (see for instance \cite{CIP}) that for any $t\in[0,T]$, 
\begin{align}\label{re-entropy}
\mathcal{H}(f(t)\;\!|\;\!\mu)+\frac{1}{4}\int_0^t\!\!\int|v-w|\,(ff_*-f'f_*')\;\!\log\frac{ff_*}{f'f_*'}\dd x\dd v\dd w\dd\sigma\dd s\le \mathcal{H}_0 . 
\end{align}
Provided that $f$ approaches $\mu$, we note that its total mass and energy
can be infinite when $\Omega=\R$. To work with integrable quantities, we introduce the function
\begin{align*}
g(v):=e^{1+c_0|v|^2/2}\mu(v)=a_0\;\!e^{1-c_0|v|^2/2}.
\end{align*}
Where $f>g$, the relative entropy density controls $\langle v\rangle^2 f$ so that $(f-g)_+$ has finite total mass and energy. In addition, the mass of $f$ is small on short space intervals. The following lemma establishes both estimates using only the relative entropy bound \eqref{re-entropy}. 

\begin{lemma}\label{eee}
For any $t\in[0,T]$, 
\begin{align}\label{vfg}
\int \langle v\rangle^2 (f-g)_+ \dd x\dd v
\le \int_{f>g} \langle v\rangle^2 f \dd x \dd v\le \frac{4\, \mathcal{H}_0}{\min\{1,c_0\}}.
\end{align}
For any space interval $S\subset\Omega$ of length $|S|\in(0,1)$, we have
\begin{align}\label{SSS}
\int_{S\times\R^3} f(t,x,v)\dd x\dd v \le \frac{\mathcal{H}_0+\int_{\R^3}\mu(v)\dd v}{|\log|S||} .
\end{align}
\end{lemma}

\begin{proof}
Since $\log z+1/z$ is increasing in $z\ge1$ and $f/\mu\ge e^{1+ c_0|v|^2/2}$ whenever $f>g$, we have 
\begin{align*}
\log\frac{f}{\mu}-1+\frac{\mu}{f}
\ge \frac{c_0}{2}|v|^2+e^{-1}e^{-c_0|v|^2/2}\ge \frac{1}{4}+\frac{c_0}{4}|v|^2{\qquad\rm in\quad} \{f>g\}, 
\end{align*}
where the fact $e^{-z}\ge 1-z$ for $z\ge0$ was used for the second inequality. Therefore, 
\begin{align*}
\int \langle v\rangle^2 (f-g)_+ \dd x \dd v
\le \int_{f>g} \langle v\rangle^2 f \dd x \dd v
\le \frac{4}{\min\{1,c_0\}}\int \left(f\log\frac{f}{\mu}-f+\mu\right)\dd x \dd v. 
\end{align*}
Together with \eqref{re-entropy}, we derive \eqref{vfg}. 

For \eqref{SSS}, we notice that
\begin{align*}
0\le f\log\frac{|S|f}{\mu}-f+\frac{\mu}{|S|}
=\left(f\log\frac f\mu-f+\mu\right)+\left(\frac{1}{|S|}-1\right)\mu+f\log|S|.
\end{align*}
Moving $f\log|S|$ to the left and integrating over $S\times\R^3$ yields
\begin{align*}
-\log|S|\int_{S\times\R^3} f\dd x\dd v
\le \mathcal{H}(f\;\!|\;\!\mu)+(1-|S|)\int_{\R^3}\mu(v)\dd v\le \mathcal{H}_0+\int_{\R^3}\mu(v)\dd v .
\end{align*}
This implies \eqref{SSS}. 
\end{proof}

We next recall one-dimensional transport identities. In the Bony-type interaction functional $\mathcal{B}_t$ below, we use the factor $\sgn(v_1-w_1)$ so that the transport term is weighted by $|v_1-w_1|$, the relative speed in the space direction. 

\begin{lemma}\label{interaction}
Let $\Omega=\R/\ell\mathbb{Z}$ with the convention that $\Omega=\R$ when $\ell=\infty$. Suppose $F$ and $q$ satisfy
\begin{align}\label{FS}
\partial_tF+v_1\partial_xF=q {\qquad\rm in\quad}(0,T)\times\Omega\times\R^3.
\end{align}
For $0<L\le\ell$, consider the function
\begin{align*}
\psi_L(z)= \left(\frac{1}{2}\sgn z-\frac{z}{L}\right) \mathbbm{1}_{\{|z|<L/2\}},\quad  -\frac{\ell}{2}<z\le\frac{\ell}{2}.
\end{align*}
Here $\psi_L$ is extended $\ell$-periodically, and $\psi_\infty(z)=\frac{1}{2}\sgn z$. Then, we have 
\begin{align}\label{interaction-L}
\begin{aligned}
(\partial_t+w_1\partial_y)\int \psi_L(x-y)\;\!\sgn(v_1-w_1)\;\!F(x,v)\dd x\dd v=\int \psi_L(x-y)\sgn(v_1-w_1)q(x,v)\dd x\dd v\\
+\int |v_1-w_1|F(y,v)\dd v -\frac{1}{L}\int_{|x|<L/2}\!|v_1-w_1|F(x+y,v)\dd x\dd v &,
\end{aligned}
\end{align}
where we omit the variable $t$ in $F,q$. In particular, take $L=\ell$ and write $\psi=\psi_\ell$. By setting
\begin{align}\label{BB}
\mathcal{B}_t:=\int\psi(x-y)\sgn(v_1-w_1)\;\! F(t,x,v)\;\!F(t,y,w)\dd x\dd y\dd v\dd w,
\end{align}
we have the interaction identity
\begin{align}\label{BBBt}
\begin{aligned}
\mathcal{B}_t' =2\int\psi(x-y)\;\!\sgn(v_1-w_1)\;\! q(x,v)\;\!F(y,w)\dd x\dd y\dd v\dd w\\
+\int |v_1-w_1|\;\!F(x,v)\;\!F(x,w)\dd x\dd v\dd w -\frac{1}{\ell}\int|v_1-w_1|F(x,v)F(y,w)\dd x\dd y\dd v\dd w&. 
\end{aligned}
\end{align}
\end{lemma}

\begin{proof}
Using \eqref{FS} and integrating by parts in $x$, we have
\begin{align*}
\partial_t\int \psi_L(x-y)\;\!\sgn(v_1-w_1)\;\!F\dd x\dd v
=\int \sgn(v_1-w_1)\,[\psi_L(x-y)\;\!q+ v_1\partial_x\psi_L(x-y) \;\!F]\dd x\dd v.
\end{align*}
The transport terms combine by the identity
\begin{align*}
(v_1\partial_x+w_1\partial_y)\;\![\psi_L(x-y)\;\!\sgn(v_1-w_1)] 
= |v_1-w_1|\,\psi_L'(x-y),
\end{align*}
where, in the sense of distributions,
\begin{align*}
\psi_L'=\delta_0-\frac{1}{L}\mathbbm{1}_{\{|z|<L/2\}},\qquad\psi_\infty'=\delta_0 .
\end{align*}
Gathering the above three identities, we arrive at \eqref{interaction-L}. 

For \eqref{BBBt}, we integrate \eqref{interaction-L} against $F(y,w)$. By \eqref{FS} and integration by parts, the left-hand side is
\begin{align*}
\int F(t,y,w)\,(\partial_t+w_1\partial_y)\!\int\psi(x-y)\sgn(v_1-w_1)\,F(x,v)\dd x\dd v\dd y\dd w\\
=\mathcal{B}_t'-\int\psi(x-y)\;\!\sgn(v_1-w_1)\,F(x,v)\,q(y,w)\dd x\dd y\dd v\dd w &,
\end{align*}
where we take $L=\ell$ and $\psi=\psi_\ell=\psi_L$. Together with the right-hand side of \eqref{interaction-L}, we obtain 
\begin{align*}
\mathcal{B}_t'=\int\psi(x-y)\;\!\sgn(v_1-w_1)\;\![q(x,v)\;\!F(y,w)+q(y,w)\;\!F(x,v)]\dd x\dd y\dd v\dd w \\
+\int |v_1-w_1|\;\!F(y,v)F(y,w)\dd y\dd v\dd w
-\frac{1}{\ell}\int |v_1-w_1|\;\!F(x,v)\;\!F(y,w)\dd x\dd y\dd v\dd w&.
\end{align*}
For the source terms involving $q$, both $\psi$ and $\sgn$ are odd so that $\psi(x-y)\;\!\sgn(v_1-w_1)$ does not change upon swapping $(x,v)$ and $(y,w)$. This thus concludes \eqref{BBBt}. 
\end{proof}

\section{Collision integral estimates}\label{integral}
This section is devoted to estimating the collision integrals associated with $(f-g)_+$ by using relative entropy and the interaction identity. We define
\begin{align*}
\mathcal{A}_t&:=\int|v-w|\,(f-g)_+(f_*-g_*)_+ \dd x\dd v\dd w,\\
\mathcal{K}&:=\int_0^T\!\!\int_{f>g}|v-w|\,|ff_* - f'f_*'|\dd x\dd v\dd w\dd\sigma\dd t.
\end{align*}
Note that $\mathcal{A}_t$ is the integral of the loss term with $f$ replaced by $(f-g)_+$, and $\mathcal{K}$ bounds the collision source in the equation satisfied by $(f-g)_+$. Indeed, it is straightforward to see that 
\begin{align*}
\mathcal{A}_t&=\int Q^-((f-g)_+,(f-g)_+)\dd x\dd v,\\
\mathcal{K}&\ge\int_0^T\!\!\int_{\{f>g\}}|Q(f,f)|\dd x\dd v\dd t .
\end{align*}
The entropy dissipation will be used to estimate $\mathcal{K}$ in terms of $\mathcal{A}_t$. 

\begin{lemma}\label{collision}
There is some $C>0$ depending only on $a_0,c_0,\mathcal{H}_0$ such that
\begin{align}\label{KKK}
\mathcal{K}^2 \le C \int_0^T (1+\mathcal{A}_t) \dd t.
\end{align}
For any $t\in[0,T]$ and any interval $S\subset\Omega$ of length $|S|\in(0,1)$, 
\begin{align}\label{QQQ}
\int_{S\times\R^3}|Q(f,f)|\dd x\dd v \le 2 \mathcal{A}_t+C .
\end{align}
\end{lemma}

\begin{proof}
By $f\le g+(f-g)_+$, we expand
\begin{align*}
ff_* &\le (f-g)_+(f_*-g_*)_+ + (f-g)_+ g_* + g(f_*-g_*)_+ + gg_*, 
\end{align*}
and similarly for $f'f_*'$. We integrate each term against $|v-w|$ over $\{f>g\}$. For the terms with two positive parts, by swapping $(v,w)\leftrightarrow(v',w')$, we have
\begin{align*}
\int_{f>g}|v-w|\,[(f-g)_+(f_*-g_*)_+ +(f'-g')_+(f_*'-g_*')_+]\dd x\dd v\dd w\dd\sigma \le 2\mathcal{A}_t.
\end{align*}
For the mixed terms, we note the symmetry within the change of variables $v\leftrightarrow w$ and $(v,w)\leftrightarrow(v',w')$. In particular, each of the mixed terms is bounded by the integral of $|v-w|\;\!(f-g)_+g_*$. Using $|v-w|\le\langle v\rangle\langle w\rangle$ and \eqref{vfg} of Lemma~\ref{eee} yields
\begin{align*}
\int |v-w|\,(f-g)_+ g_* \dd x\dd v\dd w
\le\int \langle w\rangle\,g_*\dd w\int \langle v\rangle (f-g)_+ \dd x\dd v\le C.
\end{align*}
For the remaining terms, $g'g_*'=gg_*$ and $g\le f$ on $\{f>g\}$, so that
\begin{align*}
\int_{f>g}|v-w|\,gg_*\dd x\dd v\dd w
\le \int \langle w\rangle\,g_*\dd w\int_{f>g}\langle v\rangle\,f\dd x\dd v \le C.
\end{align*}
Adding these bounds and integrating in time, we obtain 
\begin{align}\label{DDT}
\int_0^T\!\!\int_{f>g} |v-w|\,(ff_* + f'f_*') \dd x \dd v \dd w \dd\sigma \dd t
\le C \int_0^T (1 + \mathcal{A}_t) \dd t.
\end{align}
In view of the elementary inequality $2(a-b)^2\le(a^2-b^2)\log\frac{a}{b}$ for $a,b>0$, we have
\begin{align*}
|ff_*-f'f_*'|\le \frac{1}{\sqrt{2}}\;\!(ff_*+f'f_*')^{\frac{1}{2}}\bigg((ff_*-f'f_*')\log\frac{ff_*}{f'f_*'}\bigg)^{\!\frac{1}{2}}.
\end{align*}
Applying H\"older's inequality, \eqref{re-entropy} and \eqref{DDT}, we derive \eqref{KKK}. 

For \eqref{QQQ}, integrating the same expansion of $ff_*$ over $S\times\R^3\times\R^3$ against $|v-w|$ and applying the preceding estimates yields 
\begin{align*}
\int_{S\times\R^3\times\R^3}|v-w|\,ff_*\dd x\dd v\dd w \le \mathcal{A}_t+C .
\end{align*}
Since $|Q(f,f)|\le Q^++Q^-$ and $Q^+$ and $Q^-$ have the same integral in $v$, we obtain
\begin{align*}
\int_{S\times\R^3}|Q(f,f)|\dd x\dd v
\le 2\int_{S\times\R^3\times\R^3}|v-w|\,ff_*\dd x\dd v\dd w\le 2 \mathcal{A}_t+C, 
\end{align*}
which implies \eqref{QQQ}.
\end{proof}

We are going to exploit the interaction identity to estimate the time integral of $\mathcal{A}_t$. Applying~\eqref{BBBt} of Lemma~\ref{interaction} to $(f-g)_+$ controls the integral with the factor $|v_1-w_1|$ in place of $|v-w|$. We then recover the full relative speed $|v-w|$ and close the estimate using \eqref{KKK} of Lemma~\ref{collision}. 

\begin{lemma}\label{AAA}
There is some $C>0$ depending only on $a_0,c_0,\mathcal{H}_0$ such that
\begin{align*}
\int_0^T \mathcal{A}_t \dd t &\le C(1+T). 
\end{align*}
\end{lemma}

\begin{proof}
We first apply Lemma~\ref{interaction} with $F=(f-g)_+$ and $q=\mathbbm{1}_{\{f>g\}}\;\!Q(f,f)$, as they satisfy \eqref{FS}. By \eqref{vfg} of Lemma~\ref{eee} and the definition of $\mathcal{K}$, we have
\begin{align*}
\int\langle v\rangle^2F(t,x,v)\dd x\dd v\le C,\qquad
\int_0^T\!\!\int |q|\dd x\dd v\dd t\le \mathcal{K}.
\end{align*}
With $\psi$ defined in Lemma~\ref{interaction}, we have $|\psi|\le1/2$. It thus follows that 
\begin{align*}
\int_0^T\left|\int\psi(x-y)\;\!\sgn(v_1-w_1)\,q(t,x,v)\;\!F(t,y,w)\dd x\dd y\dd v\dd w\right|\dd t\le C\mathcal{K}, 
\end{align*}
and for $\Omega=\R/{\ell\mathbb{Z}}$ with $\ell\ge1$,
\begin{align*}
\frac{1}\ell\int_0^T\!\!\int|v_1-w_1|\,F(t,x,v)\;\!F(t,y,w)\dd x\dd y\dd v\dd w\dd t\le CT.
\end{align*}
For the functional $\mathcal{B}_t$ defined in \eqref{BB} of Lemma~\ref{interaction}, we also have
\begin{align*}
|\mathcal{B}_t|\le\frac{1}{2}\left(\int F(t,x,v)\dd x\dd v\right)^{\!2}\le C.
\end{align*}
Combining the above three estimates and integrating \eqref{BBBt} of Lemma~\ref{interaction} in $t$ yields
\begin{align}\label{DT}
\int_0^T\!\!\int |v_1-w_1|\,(f-g)_+(f_*-g_*)_+\dd x\dd v\dd w\dd t\le C(1+T+\mathcal{K}).
\end{align}

Next, we have to recover the full factor $|v-w|$ appearing in $\mathcal{A}_t$. Recalling the definition of $\mathcal{A}_t$ and using $\int_{\mathbb{S}^2}|\sigma_1|\dd\sigma=\frac{1}{2}$, we recast
\begin{align*}
\frac{1}{2}\int_0^T \mathcal{A}_t\dd t=\int_0^T\!\!\int|v-w|\,|\sigma_1|\,(f-g)_+(f_*-g_*)_+\dd x\dd v\dd w\dd\sigma\dd t
\end{align*}
In view of $(f-g)_+(f_*-g_*)_+\le\mathbbm{1}_{\{f>g\}}ff_*$ and $ff_*\le f'f_*'+|ff_*-f'f_*'|$, we have
\begin{align}\label{DA}
\frac{1}{2}\int_0^T \mathcal{A}_t\dd t\le \mathcal{K}+\int_0^T\!\!\int_{f>g}|v-w|\,|\sigma_1|\,f'f_*'\dd x\dd v\dd w\dd\sigma\dd t.
\end{align}
We then expand $f'f_*'$ using $f'\le g'+(f'-g')_+$, as in the proof of Lemma~\ref{collision} above. By swapping $(v,w)\leftrightarrow(v',w')$, we have 
\begin{align*}
\int |v-w|\,|\sigma_1|\,(f'-g')_+(f_*'-g_*')_+\dd x\dd v\dd w\dd\sigma
=\int |v_1-w_1|\,(f-g)_+(f_*-g_*)_+\dd x\dd v\dd w.
\end{align*}
Similarly, by swapping the variables and using \eqref{vfg} of Lemma~\ref{eee}, the remaining terms can be bounded in the same way as in the proof of Lemma~\ref{collision} so that, upon integrating in time, 
\begin{align*}
\int_0^T\!\!\int_{f>g}&|v-w|\,|\sigma_1|\,f'f_*'\dd x\dd v\dd w\dd\sigma\dd t
\le CT+\int_0^T\!\!\int|v_1-w_1|\,(f-g)_+(f_*-g_*)_+\dd x\dd v\dd w\dd t.
\end{align*}
Combining this with \eqref{DT} and \eqref{DA}, we deduce
\begin{align*}
\int_0^T \mathcal{A}_t\dd t \le C(1+T+\mathcal{K}). 
\end{align*}

Finally, applying \eqref{KKK} of Lemma~\ref{collision} and the Cauchy-Schwarz inequality implies that
\begin{align*}
\int_0^T \mathcal{A}_t\dd t\le C(1+T)+C\bigg(\!\int_0^T (1+\mathcal{A}_t)\dd t\bigg)^{\!1/2}
\le\frac{1}{2}\int_0^T \mathcal{A}_t\dd t+C(1+T). 
\end{align*}
This then concludes the proof. 
\end{proof}

\section{Pointwise estimates with characteristics}\label{cha}
We now bound the gain term by a leading part absorbed into the loss term and a flux whose integral along characteristics can be controlled. Recall the collision frequency
\begin{align*}
\nu_f(t,x,v):=\int_{\R^3}|v-w|\;\!f(t,x,w)\dd w, 
\end{align*}
so that $Q^-(f,f)=f\nu_f$. For $\eta\in(0,1)$, we define 
\begin{align*}
h_\eta(t,x,v)=\int_{\langle w\rangle\ge \eta\langle v\rangle} |w_1-v_1|\;\!f(t,x,w)\dd w. 
\end{align*}

The following estimate is pointwise in $(t,x)$. By rotation, the same estimate holds with the factor $|w_1-v_1|$ in $h_\eta$ replaced by $|(w-v)\cdot\mathbf{e}|$ for any fixed $\mathbf{e}\in\mathbb{S}^2$. 

\begin{lemma}\label{gain}
For any $p>6$, there exist some constants $\eta\in(0,1)$ and $C_p>0$ depending only on $p$ such that 
\begin{align*}
\langle v\rangle^p\;\!Q^+(f,f)\le \|\langle v\rangle^pf\|_{L^\infty_v}\left[(1-\eta)\;\!\nu_f+C_p h_\eta\right].
\end{align*}
\end{lemma}

\begin{proof}
In the standard $\omega$-representation, for each $\omega\in\mathbb{S}^2$, we decompose $w-v=s\;\!\omega+re$ with $s,r>0$ and $e\in\mathbb{S}^2\cap\omega^\perp$, so that $(w-v)\cdot\omega=s$, $v'=v+s\;\!\omega$ and $w'=v+re$. Using polar coordinates in $\omega^\perp$, we have $\!\dd w=r\dd s\dd r\dd e$. The gain term is then recast as 
\begin{align}\label{QQ+}
\begin{aligned}
Q^+(g,h)&=\frac{1}{\pi} \int_{\mathbb{S}^2}\int_{(w-v)\cdot\omega>0}
|(w-v)\cdot\omega|\,g(v')h(w')\dd w\dd\omega\\
&=\frac{1}{\pi}\! \int_{\mathbb{S}^2}\int_{\mathbb{S}^2\cap\omega^\perp}\! \left(\int_0^\infty s\;\!g(v+s\;\!\omega)\dd s\right)\! 
\left(\int_0^{\infty}r\;\!h(v+re)\dd r\right)\!\dd e\dd\omega. 
\end{aligned}
\end{align}
Let us fix $\eta\in(0,1/2)$ and set $F(w):=f(w)\mathbbm{1}_{\{\langle w\rangle\ge\eta\langle v\rangle\}}$. By symmetry and $0\le F\le f$, we have 
\begin{align}\label{QFF}
Q^+(f,f)-Q^+(F,F)=Q^+(f-F,f+F)\le2\,Q^+(f-F,f).
\end{align}

We first estimate the right-hand side of \eqref{QFF}. On the support of $(f-F)(v+s\;\!\omega)$, we have $\langle v+s\;\!\omega\rangle<\eta\langle v\rangle$. By the triangle inequality and $\omega\perp e$, it implies $s\ge(1-\eta)\langle v\rangle$ and $|v\cdot e|=|(v+s\;\!\omega)\cdot e|\le\eta\langle v\rangle$. Consequently, 
\begin{align*}
\langle v+re\rangle^2
\ge\langle v\rangle^2+r^2-2\eta\;\!r\langle v\rangle
\ge(1-\eta)\big(\langle v\rangle^2+r^2\big).
\end{align*}
Taking this into account, and using $f(v+te)\le\|\langle v\rangle^pf\|_{L^\infty_v}\langle v+te\rangle^{-p}$ and $\int_0^\infty (\langle v\rangle^2+r^2)^{-p/2}\,r\dd r=\frac{\langle v\rangle^{2-p}}{p-2}$, we deduce that on the support of $(f-F)(v+s\;\!\omega)$,
\begin{align*}
\int_0^{\infty}tf(v+re)\dd r
\le\frac{\langle v\rangle^{2-p}}{(p-2)(1-\eta)^{p/2}}\,\|\langle v\rangle^pf\|_{L^\infty_v}
\le\frac{s^2\langle v\rangle^{-p}}{(p-2)(1-\eta)^{p/2+2}}\,\|\langle v\rangle^pf\|_{L^\infty_v}.
\end{align*}
By applying \eqref{QQ+} and \eqref{QFF}, as well as $|\mathbb{S}^2\cap\omega^\perp|=2\pi$, we obtain
\begin{align*}
\langle v\rangle^p \big[Q^+(f,f)-Q^+(F,F)\big]
&\le \frac{2}{\pi}\int_{\mathbb{S}^2} \int_{\mathbb{S}^2\cap\omega^\perp}\!\int_0^\infty s(f-F)(v+s\omega)\left(\langle v\rangle^p \int_0^\infty rf(v+re)\dd r\right)\! \dd s\dd e\dd\omega\\
&\le\frac{4}{(p-2)\;\!(1-\eta)^{p/2+2}}\,\|\langle v\rangle^pf\|_{L^\infty_v}\! \int_{\mathbb{S}^2}\int_0^\infty s^3(f-F)(v+s\;\!\omega)\dd s\dd\omega
\end{align*}
Using polar coordinates $u=v+s\;\!\omega$ in the integral on the right-hand side, and $\!\dd u=s^2\dd s\dd\omega$, we derive
\begin{align}\label{QQFFNN}
\langle v\rangle^p \big[Q^+(f,f)-Q^+(F,F)\big]
\le \frac{4}{(p-2)\;\!(1-\eta)^{p/2+2}}\, \|\langle v\rangle^pf\|_{L^\infty_v} (\nu_f-\nu_F).
\end{align}

It remains to estimate $Q^+(F,F)$. Define
\begin{align*}
R(\omega):=\int_0^{\infty}s^3F(v+s\;\!\omega)\dd s.
\end{align*}
Recalling the definitions of $\nu_F$ and $h_\eta$, and using the same polar coordinates $u=v+s\;\!\omega$, we have
\begin{align*}
\nu_F=\int_{\mathbb{S}^2}R(\omega)\dd\omega,\qquad
h_\eta=\int_{\mathbb{S}^2}|\omega_1|R(\omega)\dd\omega.
\end{align*}
By noting  
\begin{align*}
\left(\int_0^{\infty}sF(v+s\;\!\omega)\dd s\right)^{\!2}
=2\int_0^{\infty}sF(v+s\;\!\omega)\int_0^stF(v+r\;\!\omega)\dd r\dd s
\le\|F\|_{L^\infty_v} R(\omega),
\end{align*}
we know from \eqref{QQ+} that 
\begin{align*}
Q^+(F,F)(v)\le\frac{\|F\|_{L^\infty_v}}{\pi} \int_{\mathbb{S}^2}\!\int_{\mathbb{S}^2\cap\omega^\perp}\!\sqrt{R(\omega)R(e)}\dd e\dd\omega.
\end{align*}
For fixed $\omega$, the length of the set $\{e\in\mathbb{S}^2\cap\omega^\perp\!: |e_1|\le|\omega_1|\}$ is bounded by $C|\omega_1|$. Thus, by symmetry and H\"older's inequality,
\begin{align*}
\iint\sqrt{R(\omega)R(e)}\dd e\dd\omega
\le2\,\bigg(\iint_{|e_1|\le|\omega_1|}R(\omega)\dd e\dd\omega\iint R(e)\dd e\dd\omega\bigg)^{\!1/2}
\le C\sqrt{\nu_Fh_\eta}.
\end{align*}
By definition, we also have $\langle v\rangle^p\|F\|_{L^\infty_v}\le\eta^{-p}\|\langle v\rangle^pf\|_{L^\infty_v}$. Together with the above two estimates and the Cauchy-Schwarz inequality, we obtain
\begin{align*}
\langle v\rangle^p\,Q^+(F,F)(v)
\le C\;\!\eta^{-p}\sqrt{\nu_Fh_\eta}\,\|\langle v\rangle^pf\|_{L^\infty_v}
\le \frac{1}{2}\,\nu_F\,\|\langle v\rangle^pf\|_{L^\infty_v} 
+ C\eta^{-2p}\;\! h_\eta\,\|\langle v\rangle^pf\|_{L^\infty_v}.
\end{align*}
Combining this with \eqref{QQFFNN} yields
\begin{align*}
\langle v\rangle^p\,Q^+(f,f)
\le\left[\frac{4\,(\nu_f-\nu_F)}{(p-2)\;\!(1-\eta)^{p/2+2}}+\frac{1}{2}\nu_F+C\eta^{-2p}\;\!h_\eta\right] \|\langle v\rangle^pf\|_{L^\infty_v}.
\end{align*}
Since $p>6$, we choose $\eta\in(0,1/2)$ sufficiently small so that $\frac{4}{(p-2)(1-\eta)^{p/2+2}}\le1-\eta$. This then proves the claimed estimate with $C_p=C\eta^{-2p}$. 
\end{proof}

The next estimate bounds the time integral of the flux $h_\eta$ along any characteristic $x_t=x+tv_1$, which is essentially a one-dimensional argument. 

\begin{lemma}\label{hhh}
Let $\eta,\varepsilon\in(0,1)$. There exists some $C_{\eta,\varepsilon}>0$ depending only on $a_0,c_0,\mathcal{H}_0,\eta,\varepsilon$ such that for every interval $I=(t_b,t_e)$
with $0\le t_b<t_e\le T$,
\begin{align*}
\sup_{\Omega\times\R^3}\int_I h_\eta(t,x+tv_1,v)\dd t
\le \varepsilon+C_{\eta,\varepsilon}\int_I(1+\mathcal{A}_t)\dd t.
\end{align*}
\end{lemma}

\begin{proof}
In view of \eqref{SSS} in Lemma~\ref{eee}, we choose the length of the space interval $S$ so that the right-hand side of \eqref{SSS} equals $\varepsilon$. More precisely, 
\begin{align}\label{eq:flux-mass}
\int_{S\times\R^3}f(t,x,v)\dd x\dd v\le\varepsilon,
\quad\ |S|=\exp\!\left[-\frac{1}{\varepsilon}
\left(\mathcal{H}_0+\int\mu\dd v\right)\right]<1.
\end{align}
By \eqref{vfg} of Lemma~\ref{eee},
\begin{align}\label{eq:flux-moment}
\int_{S\times\R^3}\langle v\rangle f(t,x,v)\dd x\dd v
\le |S|\int_{\R^3}\langle v\rangle g\dd v+\int_{S\times\R^3}\langle v\rangle(f-g)_+\dd x\dd v\le C.
\end{align}

For $x\in\Omega$, take $S=(x-|S|/2,x+|S|/2)$ with the length chosen in \eqref{eq:flux-mass}, and write $x_t:=x+tv_1$. For fixed $v$, we apply \eqref{interaction-L} of Lemma~\ref{interaction} with $L=|S|$ to
\begin{align*}
F(t,y,w)=\mathbbm{1}_{\{\langle w\rangle\ge\eta\langle v\rangle\}}f(t,y,w),\qquad
q(t,y,w)=\mathbbm{1}_{\{\langle w\rangle\ge\eta\langle v\rangle\}}\;\!Q(f,f)(t,y,w),
\end{align*}
as they satisfy \eqref{FS}. By definition, $h_\eta(t,x_t,v)=\int_{\R^3}|w_1-v_1|F(t,x_t,w)\dd w$. Therefore, \eqref{interaction-L} of Lemma~\ref{interaction} can be recast as
\begin{align*}
h_\eta(t,x_t,v)=\;&\frac{\dd}{\dd t}\int\psi_{|S|}(y-x_t)
\sgn(w_1-v_1)F(t,y,w)\dd y\dd w\\
&-\int\psi_{|S|}(y-x_t)\sgn(w_1-v_1)\,q(t,y,w)\dd y\dd w + \frac{1}{|S|}\int_{S+tv_1}h_\eta(t,y,v)\dd y.
\end{align*}
Integrating over $I=(t_b,t_e)$ and using $|\psi_{|S|}|\le1/2$, we obtain
\begin{align*}
\int_I h_\eta(t,x_t,v)\dd t
\le&\ \frac{1}{2}\int_{(S+t_bv_1)\times\R^3}f(t_b,y,w)\dd y\dd w
+\frac{1}{2}\int_{(S+t_ev_1)\times\R^3}f(t_e,y,w)\dd y\dd w\\
&\,+ \frac{1}{2}\int_I\int_{(S+tv_1)\times\R^3}
|Q(f,f)(t,y,w)|\dd y\dd w\dd t
+\frac{1}{|S|}\int_I\int_{S+tv_1}h_\eta(t,y,v)\dd y\dd t .
\end{align*}
By \eqref{eq:flux-mass}, the two endpoint terms together are at most $\varepsilon$. The collision term involving $Q$ is bounded by \eqref{QQQ} of Lemma~\ref{collision}. On $\langle w\rangle\ge\eta\langle v\rangle$, we have $|w_1-v_1|\le(1+\eta^{-1})\langle w\rangle$. By \eqref{eq:flux-moment}, the last term above is bounded by
$C_\eta|I|/|S|$. We hence conclude that
\begin{align*}
\int_I h_\eta(t,x_t,v)\dd t
\le \varepsilon +\frac{C_\eta}{|S|}\int_I(1+\mathcal{A}_t)\dd t .
\end{align*}
Since $|S|$ depends only on $\varepsilon,\mathcal{H}_0,a_0,c_0$, taking the supremum in $(x,v)$ implies the desired result.
\end{proof}

\section{Weighted pointwise estimates}\label{con}

\begin{proof}[Proof of Theorem~\ref{www}]
Let $\eta\in(0,1)$ and $C_p\ge1$ be the constants in Lemma~\ref{gain}. Define
\begin{align*}
M_t:=\sup\nolimits_{\,0\le\tau\le t}\|\langle v\rangle^p f(\tau)\|_{L^\infty_{x,v}},\quad\ \ 
\Lambda_t:=\eta\;\!M_0+(1-\eta)\;\!M_t. 
\end{align*}
Here $t\in[0,T]$ is fixed. By Lemma~\ref{gain}, for any $s\in[0,t]$, we have
\begin{align*}
\langle v\rangle^p\;\!Q(f,f)
= \langle v\rangle^p\;\!Q^+(f,f)-\langle v\rangle^p f\;\!\nu_f
\le \left[(1-\eta)M_s-\langle v\rangle^p f\right]\nu_f+C_p M_s\;\!h_\eta. 
\end{align*}
Since $M_s\le M_t$ for $0\le s\le t$, we have $\Lambda_t\ge(1-\eta)M_s$. Therefore, whenever $\langle v\rangle^p f(s,x,v)>\Lambda_t$, 
\begin{align*}
\langle v\rangle^p\;\!Q(f,f)(s,x,v)\le C_p M_s\;\!h_\eta(s,x,v).
\end{align*}
In view of \eqref{Bol}, we obtain
\begin{align*}
(\partial_s+v_1\partial_x)[\langle v\rangle^p f(s,x,v)-\Lambda_t]_+
=\mathbbm{1}_{\{\langle v\rangle^p f>\Lambda_t\}}\langle v\rangle^p\;\!Q(f,f)(s,x,v)
\le C_p M_s\;\!h_\eta(s,x,v). 
\end{align*}
Since $(\langle v\rangle^p f_0-\Lambda_t)_+=0$, the time integration along $x_s:=x+s\;\!v_1$ yields that
\begin{align*}
\langle v\rangle^p f(s,x_s,v) -\Lambda_t
\le [\langle v\rangle^p f(s,x_s,v)-\Lambda_t]_+
\le C_p\int_0^t M_s\;\!h_\eta(s,x_s,v)\dd s. 
\end{align*}
By taking the supremum in $(x,v)$ and then in $s\in[0,t]$, we obtain
\begin{align*}
\eta\;\!\big(M_t-M_0\big)= M_t-\Lambda_t\le C_p\;\!\sup_{x,v}\int_0^t M_s\;\!h_\eta(s,x_s,v)\dd s
\end{align*}
By interchanging the order of integration, 
\begin{align*}
\int_0^t M_s\;\!h_\eta(s,x_s,v)\dd s
=\int_0^t\int_0^{M_t}\!\!\mathbbm{1}_{\{M_s>\lambda\}} h_\eta(s,x_s,v)\dd\lambda\dd s
=\int_0^{M_t}\!\!\int_{\{s\in[0,t]:\;\!M_s>\lambda\}}\!h_\eta(s,x_s,v)\dd s\dd\lambda.
\end{align*}
Since $M_t$ is nondecreasing, each nonempty $\{s\in[0,t]:M_s>\lambda\}$ is an interval ending at $t$. Combining the above two results and applying Lemma~\ref{hhh} with $\varepsilon=\eta/(2C_p)$, we deduce
\begin{align*}
\eta\;\!\big(M_t-M_0\big)\le\frac{\eta}{2}\;\!M_t+C_0\!\int_0^t(1+\mathcal{A}_s)M_s\dd s,
\end{align*}
where $C_0>0$ depends only on $a_0,c_0,\mathcal{H}_0,p$. This implies
\begin{align*}
M_t\le2M_0+C_0\!\int_0^t(1+\mathcal{A}_s)M_s\dd s.
\end{align*}
By Gronwall's inequality, 
\begin{align*}
M_t\le 2M_0\exp\!\left(C_0\!\int_0^t(1+\mathcal{A}_s)\dd s\right). 
\end{align*}
Applying Lemma~\ref{AAA} then completes the proof. 
\end{proof}

We briefly sketch how the unconditional estimate yields the global well-posedness. 

\begin{proof}[Proof of Corollary~\ref{gwp}]
In the periodic case, local well-posedness in the weighted class follows from \cite[Lemma~6.4]{Cao} via characteristic iteration (see for instance \cite[Proposition~2.1 and Section~5.2]{DHWY}). Theorem~\ref{www} and the local estimate allow the solution to be continued globally. On the line, the period-uniform bound in Theorem~\ref{www} and the localized $L^1(\langle v\rangle^2\dd x\dd v)$ estimate for the difference of two solutions (see \cite[Lemma~5.13]{GMM}) give uniqueness. 
\end{proof}

{\itshape We conclude with a remark on collision kernels beyond the hard-sphere model. For the usual inverse-power-law interactions, the kinetic exponent $\gamma\in(-3,1)$, with the hard-sphere limit $\gamma=1$; see \cite{CIP} for background. 

One may also replace the hard-sphere factor $|v-w|$ in $Q$ by a collision kernel comparable to $|v-w|^\gamma$ with $\gamma\in(-3,2]$. For $\gamma\in[1,2]$, the unconditional weighted estimate extends to these kernels. As in Lemma~\ref{AAA}, the proof uses one-dimensional interaction functionals to control the collision integral. 

The threshold $\gamma=1$ in the argument of Lemma~\ref{AAA} can be seen directly from the scaling of the Boltzmann equation. Let $\delta\in(0,1]$. For the kernel $|v-w|^\gamma$, if $f$ is a solution, then so is
\begin{align*}
f_\delta(t,x,v)=f(\delta^{3+\gamma}t,\;\!\delta^{2+\gamma}x,\;\!v/\delta).
\end{align*}
By a change of variables, the measure $\!\dd t\dd x\dd v\dd w$ contributes a factor $\delta^{-(3+\gamma)-(2+\gamma)+6}=\delta^{1-2\gamma}$. Hence the collision integral and the integral controlled by the interaction functional scale as
\begin{align*}
\int_0^{T/\delta^{3+\gamma}}\!\!\int|v-w|^\gamma f_\delta f_{\delta*}\dd x\dd v\dd w\dd t&=\delta^{1-\gamma}\!\int_0^T\!\!\int|v-w|^\gamma ff_*\dd x\dd v\dd w\dd t,\\
\int_0^{T/\delta^{3+\gamma}}\!\!\int|v_1-w_1|\;\!f_\delta f_{\delta*}\dd x\dd v\dd w\dd t
&=\delta^{2-2\gamma}\!\int_0^T\!\!\int|v_1-w_1|\;\!ff_*\dd x\dd v\dd w\dd t.
\end{align*}
For $\gamma<1$, the interaction integral carries an extra factor $\delta^{1-\gamma}$, which degenerates to zero as $\delta\to0$. At small relative speeds, the first-order interaction estimate alone is too weak to control the collision integral. The same scaling obstruction appears in Lemma~\ref{hhh}.}

\end{document}